\documentclass[12pt,a4paper]{amsart}
\usepackage[table,x11names]{xcolor}
\usepackage[left=2cm,right=2cm,
    top=2cm,bottom=2cm,bindingoffset=0cm]{geometry}

\usepackage{mathtools}

\usepackage{soul}
\usepackage{color}

\usepackage{nicefrac}
\usepackage{dirtytalk}

\usepackage{graphicx}
\graphicspath{ {./images/} }
\usepackage{subcaption}
\usepackage[export]{adjustbox}
\usepackage{wrapfig}

\usepackage{yfonts}

\usepackage{quiver}

\usepackage{multicol}
\usepackage{enumitem}

\usepackage{amsmath}
\usepackage{empheq}
\usepackage{epsfig}
\usepackage{amsthm}
\usepackage{amssymb}
\usepackage{mathrsfs}
\usepackage{bm}
\usepackage{listings}
\usepackage[usestackEOL]{stackengine}

\usepackage{float}
\numberwithin{equation}{section}
\usepackage{bm}

\usepackage{longtable}
\usepackage{makecell}
\usepackage[all]{xy}
\usepackage{longtable}
\usepackage{rotating}
\input xy
\xyoption{all}
\usepackage{multirow}
\usepackage{nicematrix}
\usepackage{xltabular}
\usepackage{tabularray}

\newtheorem{theorem}{Theorem}[section]
\newtheorem{lemma}{Lemma}[section]
\newtheorem*{lemma*}{Lemma}
\newtheorem*{corollary*}{Corollary}
\newtheorem{corollary}{Corollary}[section]
\theoremstyle{definition}

\newtheorem*{proposition*}{Proposition}

\newtheorem{remark}{Remark}[section]
\newtheorem*{remark*}{Remark}
\newtheorem*{question*}{Question}

\usepackage{manfnt}

\usepackage{hyperref}
\hypersetup{
    colorlinks=true,
    linkcolor=blue,
    filecolor=magenta,      
    urlcolor=blue,
    citecolor=blue
}
\usepackage[nameinlink]{cleveref}
\usepackage{tikz-cd}
\usetikzlibrary{babel}

\DeclareMathOperator{\PGL}{PGL}

\DeclareMathOperator{\cone}{cone}

\DeclareMathOperator{\ord}{ord}

\DeclareMathOperator{\conv}{conv}
\DeclareMathOperator{\Aut}{Aut}

\DeclareMathOperator{\Bl}{Bl}

\DeclareMathOperator{\rank}{rk}

\DeclareMathOperator{\Sing}{Sing}

\DeclareMathOperator{\Bir}{Bir}
\DeclareMathOperator{\Cl}{Cl}

\newcommand{\M}{\mathcal{M}}

\newcommand{\PP}{\mathbb{P}^1}

\makeatletter
\let\save@mathaccent\mathaccent
\newcommand*\if@single[3]{%
  \setbox0\hbox{${\mathaccent"0362{#1}}^H$}%
  \setbox2\hbox{${\mathaccent"0362{\kern0pt#1}}^H$}%
  \ifdim\ht0=\ht2 #3\else #2\fi
  }
\newcommand*\rel@kern[1]{\kern#1\dimexpr\macc@kerna}
\newcommand*\widebar[1]{\@ifnextchar^{{\wide@bar{#1}{0}}}{\wide@bar{#1}{1}}}
\newcommand*\wide@bar[2]{\if@single{#1}{\wide@bar@{#1}{#2}{1}}{\wide@bar@{#1}{#2}{2}}}
\newcommand*\wide@bar@[3]{%
  \begingroup
  \def\mathaccent##1##2{%
    \let\mathaccent\save@mathaccent
    \if#32 \let\macc@nucleus\first@char \fi
    \setbox\z@\hbox{$\macc@style{\macc@nucleus}_{}$}%
    \setbox\tw@\hbox{$\macc@style{\macc@nucleus}{}_{}$}%
    \dimen@\wd\tw@
    \advance\dimen@-\wd\z@
    \divide\dimen@ 3
    \@tempdima\wd\tw@
    \advance\@tempdima-\scriptspace
    \divide\@tempdima 10
    \advance\dimen@-\@tempdima
    \ifdim\dimen@>\z@ \dimen@0pt\fi
    \rel@kern{0.6}\kern-\dimen@
    \if#31
      \overline{\rel@kern{-0.6}\kern\dimen@\macc@nucleus\rel@kern{0.4}\kern\dimen@}%
      \advance\dimen@0.4\dimexpr\macc@kerna
      \let\final@kern#2%
      \ifdim\dimen@<\z@ \let\final@kern1\fi
      \if\final@kern1 \kern-\dimen@\fi
    \else
      \overline{\rel@kern{-0.6}\kern\dimen@#1}%
    \fi
  }%
  \macc@depth\@ne
  \let\math@bgroup\@empty \let\math@egroup\macc@set@skewchar
  \mathsurround\z@ \frozen@everymath{\mathgroup\macc@group\relax}%
  \macc@set@skewchar\relax
  \let\mathaccentV\macc@nested@a
  \if#31
    \macc@nested@a\relax111{#1}%
  \else
    \def\gobble@till@marker##1\endmarker{}%
    \futurelet\first@char\gobble@till@marker#1\endmarker
    \ifcat\noexpand\first@char A\else
      \def\first@char{}%
    \fi
    \macc@nested@a\relax111{\first@char}%
  \fi
  \endgroup
}
\makeatother

\definecolor{myblue}{rgb}{0.95,0.975,1}

\makeatother
\makeatletter

\begin{document}
\NewTblrTheme{mytheme}{ 
\SetTblrStyle{firstfoot}{\itshape} 
\SetTblrStyle{middlefoot}{\itshape} 
\SetTblrStyle{middlehead}{\itshape}
\SetTblrStyle{lasthead}{\itshape}
}
\title{A counterexample to the Cheltsov--Koll\'ar question}
\author{Nikolai Stor}

\date{\today}

\begin{abstract}
We construct a terminal $\mathbb{Q}$-factorial toric Fano fourfold $X$ and, for each positive integer $n$, finite subgroups $H_n\lhd G_n\subseteq\Aut(X)$ with $|H_n| = 192n^4$ and $[G_n:H_n]=2$. For every $n\geq 4$, $X$ is $H_n$-birationally rigid but not $G_n$-birationally rigid. This gives a negative answer to the geometric form of the Cheltsov--Koll\'ar question.
\end{abstract}

\maketitle

\section{Introduction}
We work over $\mathbb{C}$. Let $X$ be a projective variety and let $H\subseteq G$ be finite subgroups of $\Aut(X)$ such that $X$ is $H$-Fano. It is known (see \cite[Remark 6.5]{FinColCheltsovShramov}) that $H$-birational superrigidity implies $G$-birational superrigidity. It is natural to ask whether the same holds for birational rigidity. This leads to the following geometric version of a question of Koll\'ar \cite[\S1]{YasinskyDelPezzo}.
\begin{question*}[Cheltsov--Koll\'ar] 
Suppose that $X$ is $H$-birationally rigid. Is $X$ necessarily $G$-birationally rigid? \end{question*}
At first sight, one might expect the answer to be positive. Indeed, given a birational $G$-map $\varphi\colon X\dashrightarrow Y$, we can always make $\varphi$ $H$-equivariant by letting $H$ act on $Y$ via $h\mapsto\varphi h\varphi^{-1}$. However, a $G$-Fano variety $Y$ need not be $H$-Fano, since the rank of the invariant class group may increase upon restriction to $H$. Nevertheless, the answer is positive in dimension two:
\begin{theorem}[Yasinsky, \protect{\cite{YasinskyDelPezzo}}]
Suppose that $\dim X=2$. If $X$ is $H$-birationally rigid, then it is $G$-birationally rigid.
\end{theorem}
For threefolds, the answer is expected to be negative in general, although no counterexample is known. The answer is positive for $\mathbb P^3$ \cite{FinColCheltsovShramov}, cubic threefolds \cite{Avilov2018SingularCubicHypersurfaces,CheltsovTschinkelZhang2025SingularCubics,CheltsovKrylovMau2026RigidCubics}, and $(\mathbb P^1)^3$ \cite{ToricGsolid,Stor2026TripleProduct}. For further examples, see \cite{Avilov2016TwoQuadrics,Avilov2019FifteenNodes,Cheltsov2023Kummer,DoubVerCones,CheltsovTschinkelZhang2025SegreBurkhardt}.

The main result of this paper gives a negative answer to the Cheltsov--Koll\'ar question in dimension four:
\begin{theorem}
\label{main-theorem-introduction}
There exists a toric Fano fourfold $X$ whose automorphism group contains infinitely many pairs of finite subgroups $H_n\subseteq G_n$ with $[G_n:H_n]=2$ such that $X$ is $H_n$-birationally rigid but not $G_n$-birationally rigid.
\end{theorem}
Our construction exploits precisely this increase in the rank of the invariant class group. Namely, $X$ is $G_n$-birational to a $G_n$-Fano fourfold $Y\not\cong X$ whose $H_n$-invariant class group has rank two. In particular, $Y$ is not $H_n$-Fano.

Koll\'ar's original question concerns the descent of birational rigidity from the algebraic closure of the ground field. It is studied in \cite{CCOPY26} for real Fano threefolds and, more generally, for arbitrary algebraic field extensions in \cite{KY26} for del Pezzo surfaces. The mixed arithmetic-geometric case is discussed in \cite[\S6.2]{YasinskyDelPezzo}.
\subsection*{Acknowledgements}
The author is very grateful to his supervisor, Ivan Cheltsov, for invaluable discussions and help during the preparation of this paper. The author’s work was supported by the UKRI Centre for Doctoral Training in Algebra, Geometry and Quantum Fields (AGQ), Grant Number EP/Y035232/1.

\subsection*{AI Disclosure}
The idea of searching for a counterexample to the Cheltsov--Koll\'ar question among toric varieties goes back to Cheltsov, Dubouloz, and Kishimoto \cite{ToricGsolid}. Their investigation in dimension~$3$ did not yield a
counterexample. The example presented here was identified by OpenAI's ChatGPT
Astra~6 through an exhaustive search using techniques from toric
geometry. The author subsequently developed and wrote the proof
that this example has the required birational rigidity properties,
using standard techniques in equivariant birational geometry.
The author takes full responsibility for the mathematical content
and correctness of the results presented in this paper.

\section{Preliminaries}
Let $G$ be a finite group acting faithfully on a normal projective variety $X$. We say that $X$ is a \emph{$G$-Fano variety} if it is a terminal Fano variety such that $\rank \Cl(X)^G = 1$. A rational map $f\colon X\dashrightarrow Y$ of $G$-varieties is called a \emph{rational $G$-map} if there exists $\sigma\in\Aut(G)$ such that $f\circ g=\sigma(g)\circ f$ for every $g\in G$. With this convention, we denote by $\Aut^G(X)$ and $\Bir^G(X)$ the normalisers of $G$ in $\Aut(X)$ and $\Bir(X)$, respectively. By a \emph{$G$-centre} of canonical/non-canonical/log-canonical/non-log-canonical singularities we mean the union of the $G$-translates of an irreducible centre of the corresponding singularities. For the definitions of $G$-birational rigidity and $G$-birational superrigidity, we refer to \cite[\S3.1]{IcosahedronCheltsovShramov}.

The main tool for our proof is the following form of the Noether--Fano criterion:
\begin{theorem}[\protect{\cite[Theorem 3.3.1]{IcosahedronCheltsovShramov}}]
\label{thm:Noether-Fano}
Let $X$ be a $G$-Fano variety. Let $\Gamma$ be a subgroup of $\Bir^G(X)$ that contains $\Aut^G(X)$. Suppose that for every non-empty $G$-invariant mobile linear system $\M$ on $X$, there exists $\xi \in \Gamma$ such that the log pair $(X,\lambda\xi_*\M)$ has canonical singularities, where $\lambda$ is a positive rational number such that \[K_X + \lambda\xi_*\M \sim_{\mathbb{Q}}0.\] Then $X$ is $G$-birationally rigid and $\Bir^G(X) = \Gamma$.
\end{theorem}

\section{The varieties and the groups}
Let $X$ be the quotient of $(\mathbb{P}^1)^4$ by the involution \[\iota\colon([x_1:y_1],[x_2:y_2],[x_3:y_3],[x_4:y_4])
\mapsto([-x_1:y_1],[-x_2:y_2],[-x_3:y_3],[-x_4:y_4]).\]
Let $q\colon (\mathbb{P}^1)^4\to X$ be the quotient morphism, and put $z_i=x_i/y_i$. The open torus of $X$ and its cocharacter and character lattices are \[T=(\mathbb C^{\times})^4/\langle(-1,-1,-1,-1)\rangle,\quad
 N=\mathbb Z^4+\tfrac12\mathbb Z(1,1,1,1),\quad
 M=\{a\in\mathbb Z^4\mid\textstyle\sum a_i\in2\mathbb Z\}. \] We take the (reduced) toric boundary $D=X\setminus T$ as a representative of the anticanonical class $-K_X$. Let $e_1,\ldots,e_4$ be the standard basis of $\mathbb Z^4$; the fan of $X$ consists of the orthants $\cone(\varepsilon_1e_1,\ldots,\varepsilon_4e_4)$ and their faces, where $\varepsilon_i=\pm1$.
It is the face fan of $\conv(\pm e_1,\ldots,\pm e_4)$, with anticanonical polytope $[-1,1]^4\subset M_{\mathbb{Q}}$. The fixed locus of $\iota$ consists of the sixteen coordinate points. Thus $q$ is quasi-\'etale, and $X$ is a terminal $\mathbb Q$-factorial Fano fourfold with sixteen singularities of type $\frac12(1,1,1,1)$. 

Let $G  \cong (\mu_2)^4 \rtimes S_4$ be the group generated by permutations of the factors and inversions $[x_i:y_i]\mapsto[y_i:x_i]$, and let $H\cong (\mu_2)^3 \rtimes S_4$ be its subgroup allowing inversions in an even number of factors. For a positive integer $n$, let $T[n]$ denote the $n$-torsion subgroup of $T$ and put \[H_n=T[n]\rtimes H,\quad G_n=T[n]\rtimes G.\] In particular, $|G_n| = 384n^4$, $|H_n| = 192n^4$, and $[G_n:H_n] = 2$ for every $n$. The singular points form two $H_n$-orbits $\Omega_+$ and $\Omega_-$, according to the even or odd number of infinite coordinates. Since $H_n$ permutes the ruling classes transitively, we have $\operatorname{Cl}(X)_{\mathbb Q}^{H_n}=\mathbb Q[-K_X]$, and $X$ is $H_n$-Fano.

\subsection{The second \texorpdfstring{$G_n$}{Gn}-model}
Define the complete intersection of three quadrics \[Y=\{u_1v_1=u_2v_2=u_3v_3=u_4v_4\}\subset\mathbb P^7_{[u_1:v_1:u_2:v_2:u_3:v_3:u_4:v_4]}.\]
The action of $T$ on $Y$ is given by\[ \widebar{(a_1,\dots,a_4)}\cdot
[u_1:v_1:\dots:u_4:v_4]=
[a_1u_1:a_1^{-1}v_1:\dots:a_4u_4:a_4^{-1}v_4],
\quad\widebar{(a_1,\dots,a_4)}\in T,\] where $(a_1,\dots,a_4)$ is the element of the open torus of $(\mathbb{P}^1)^4$. The orbit map of $[1:\cdots:1]$ identifies $T$ with the open torus of $Y$.
The permutations of the factors in $G$ permute the pairs $(u_i,v_i)$, and inversion of the $i$th factor swaps $u_i$ and $v_i$.
The subgroup $H_n$ allows only an even number of swaps.

The fan of $Y$ is the face fan of $[-\frac12,\frac12]^4\subset N_{\mathbb Q}$. In particular, $Y$ has terminal singularities. By adjunction, $-K_Y=2\mathcal O_Y(1)$.
The singular locus of $Y$ consists of the coordinate lines
joining coordinate points from different pairs.
In particular, $Y$ is not isomorphic to $X$. The sixteen toric boundary divisors of $Y$ are obtained by
setting one coordinate in each pair equal to zero.
They form a single $G_n$-orbit and two $H_n$-orbits,
distinguished by the parity of the number of vanishing $v_i$.
Since $M^H=0$, the toric divisor sequence gives
\[\rank\operatorname{Cl}(Y)^{G_n}=1,\quad \rank\operatorname{Cl}(Y)^{H_n}=2.\] Thus, $Y$ is $G_n$-Fano but not $H_n$-Fano.

The rational map \[ \widebar{\psi}\colon(\mathbb{P}^1)^4\dashrightarrow Y,\quad
(z_1,z_2,z_3,z_4)\mapsto[z_1:z_1^{-1}:\cdots:z_4:z_4^{-1}] \] descends to a rational $G_n$-map $\psi\colon X\dashrightarrow Y$. Its restriction to the dense tori is an isomorphism, so $\psi$ is birational. Thus, $X$ is not $G_n$-birationally rigid. The map $\psi$ starts with the ordinary blow-up $\pi\colon\widetilde X\to X$ of $\Sing(X)$. Indeed, it follows from the formula for $\widebar{\psi}$ that the induced map $\widetilde\psi\colon\widetilde X\dashrightarrow Y$ maps the sixteen exceptional divisors birationally onto the sixteen toric boundary divisors of $Y$. Thus, $\widetilde\psi^{-1}$ is small.

The following theorem provides a counterexample to the Cheltsov--Koll\'ar question:
\begin{theorem}
\label{main-theorem}
For all $n\geq 4$, the $H_n$-Fano variety $X$ is $H_n$-birationally rigid but is not $G_n$-birationally rigid.
\end{theorem}

\section{Proof}
Throughout this section, we assume that $n\geq4$, unless stated otherwise. Let $(X,\lambda\M)$ be a log pair such that $\M$ is a non-empty $H_n$-invariant mobile linear system and $\lambda\M\sim_{\mathbb Q}-K_X$, where $\lambda$ is a positive rational number. We first exclude centres of non-canonical singularities meeting $T$. We then show that every such centre contained in $D$ is a singular point of $X$. Finally, we untwist the two singular orbits using two involutive birational $H_n$-maps.

\subsection{Centres meeting the open torus}
\begin{lemma}
\label{lem:torus-centres}
The log pair $(X,\lambda\M)$ has no
$H_n$-centres of non-canonical singularities meeting $T$.
\end{lemma}
\begin{proof}
Let $C$ be an $H_n$-centre of non-canonical singularities of
$(X,\lambda\M)$ of codimension $c$ meeting $T$.
Put $Z=q^{-1}(C)_{\mathrm{red}}$.
Since $q$ is \'etale over $T$, the subvariety $Z$ is a centre
of non-canonical singularities of $((\mathbb P^1)^4,\lambda q^*\M)$
for the lift of $H_n$ and hence, by \cite[Remark~3.6]{BirRigAlpha},
a centre of non-log-canonical singularities of
$\left((\mathbb P^1)^4,\frac{c}{c-1}\lambda q^*\M\right)$.

Following \cite[Corollaries~6.18 and~8.5]{GbirPnChelstov}, we prove by induction on $c$, starting with $c=2$, that the log pair $\left((\mathbb P^1)^4,\frac{c}{c-1}\lambda q^*\M\right)$ has no centres of non-log-canonical singularities of codimension $c$ meeting $q^{-1}(T)$.
Thus, let $Z$ be an arbitrary such centre for the lift of $H_n$.

After reordering the factors, we may assume that the projection
onto the first $4-c$ factors is dominant on an irreducible
component of $Z$. Let $S\cong(\mathbb P^1)^c$ be a general
fibre of this projection and put $\M_S=(q^*\M)|_S$.
Then $Z\cap S$ is a non-empty finite $(\mu_n)^c$-invariant
subset of $q^{-1}(T)$. Since $(\mu_n)^c$ acts freely on
$q^{-1}(T)$, we have $|Z\cap S|\geq n^c$.
Moreover, since $S$ is a general fibre, the pair
$\left(S,\frac{c}{c-1}\lambda\M_S\right)$ is not log-canonical
at any point of $Z\cap S$.

If $c=2$, Corti's inequality \cite[Theorem~3.1]{SingCorti} gives \[|Z\cap S|<\lambda^2\M_S^2=(-K_S)^2=8,\] which is impossible since $|Z\cap S|\geq n^2\geq 9$.

Now suppose that $c>2$. Since $\frac{c}{c-1}$ decreases with $c$, it follows from mobility and the induction hypothesis that the pair $\left((\mathbb P^1)^4,\frac{c}{c-1}\lambda q^*\M\right)$ has no centres of non-log-canonical singularities of codimension less than $c$ meeting $q^{-1}(T)$. Thus, for a rational number $0<\mu<\lambda$ sufficiently close
to $\lambda$, every point of $Z\cap S$ is an isolated point
of the subscheme defined by the multiplier ideal $\mathcal J$
of the log pair $\left(S,\frac{c}{c-1}\mu\M_S\right)$.
Since $\lambda\M_S\sim_{\mathbb Q}-K_S$ and
$\frac{c}{c-1}\leq\frac32$, Nadel vanishing
\cite[Corollary~9.4.15(i)]{LazarsfeldPositivityII} gives \[n^c\leq |Z\cap S|\leq
    h^0(S,\mathcal O_S(1,\ldots,1))=2^c,\] a contradiction.
\end{proof}

\subsection{Centres in the boundary other than the singular points of \texorpdfstring{$X$}{X}}
\begin{lemma}
\label{lem:boundary-centres}
The log pair $(X,\lambda\M)$ has no $H_n$-centres of non-canonical singularities whose generic points lie in the boundary $D$ outside of $\Sing(X)$.
\end{lemma}
\begin{proof}
Let $C\subset D$ be an irreducible subvariety whose generic point $\eta_C$ lies in $X_{\mathrm{reg}}$. Let $Q\cong(\mathbb P^1)^3/\langle(-1,-1,-1)\rangle$ be a boundary component containing $C$, and let $F_n$ be its stabiliser in $H_n$. We want to show that $\alpha_{F_n}(Q)=1$ in order to apply inversion
of adjunction. The lift of $F_n$ to
$(\mathbb P^1)^3$ contains $(\mu_n)^3\rtimes S_4$. Thus, let us first prove that
$\alpha_{(\mu_n)^3\rtimes S_4}((\mathbb P^1)^3)=1$ for $n\geq4$.
By \cite[Theorem~1.52]{CalabiProblem}, for the lower bound it is
sufficient for $(\mu_n)^3\rtimes S_4$ to have no invariant
$(1,1,1)$-surfaces, no fixed points, and no invariant smooth rational
$(d,d,d)$-curves with $d\leq4$.
Since the monomials of multidegree $(1,1,1)$ have distinct $(\mu_n)^3$-characters, every $(\mu_n)^3$-invariant $(1,1,1)$-surface is a union of three coordinate divisors, one from each factor. Since the subgroup of $S_4$ of even inversions acts freely both on these eight surfaces and on the eight torus-fixed points, the first two conditions are satisfied.
The curve condition follows from
\cite[Corollary~4.1]{Stor2026TripleProduct}.
The toric boundary then gives the upper bound.

Hence, by quasi-\'etaleness and \cite[Lemma~1.46]{CalabiProblem}, $\alpha_{F_n}(Q)\geq1$, with equality
again given by the toric boundary.
Let $Q'$ be the opposite boundary component. Since $2Q\sim2Q'$ and $Q\cap Q'=\varnothing$, we have $Q\vert_Q\sim_{\mathbb Q}0$. Thus $\lambda\M|_Q\sim_{\mathbb Q}-K_Q$, and inversion of adjunction near the generic point of the centre, where $X$ is smooth and hence $Q$ is Cartier, gives us canonicity, as desired.
\end{proof}

\subsection{Two birational \texorpdfstring{$H_n$}{Hn}-maps and degree descent}
\label{sec:degree-descent}
We construct two birational $H_n$-maps of $X$. Consider the monomials \[
 U_i=x_i\prod_{j\ne i}y_j,\quad V_i=y_i\prod_{j\ne i}x_j,\quad i=1,\dots,4.
\] Define a rational map $\widebar{\chi}$ as \[\widebar{\chi}\colon(\mathbb{P}^1)^4 \dashrightarrow Y, \quad ([x_1:y_1],[x_2:y_2],[x_3:y_3],[x_4:y_4]) \mapsto [U_1:V_1:U_2:V_2:U_3:V_3:U_4:V_4].\] This map is $\iota$-invariant, hence descends to a map $\chi\colon X \dashrightarrow Y$. It is birational since the ratios of its coordinates on the open torus generate the field of $\iota$-invariant rational functions. From the description of the action of $H_n$ on $X$ and $Y$, we can see that $\chi$ is a birational $H_n$-map. The (scheme-theoretic) base locus of $\chi$ is $\Omega_+$. Indeed, at every point of $(\mathbb P^1)^4\setminus q^{-1}(\Omega_+)$, at least one of the $U_i,V_i$ is non-zero. Let $p\in\Omega_+$; by transitivity, we may assume that $p=q(0,0,0,0)$, with local coordinates $z_i=x_i/y_i$ upstairs. The base ideal is locally \[(z_i z_j \mid i\leq j) = (z_1,z_2,z_3,z_4)^{\langle \iota\rangle} = \mathfrak{m}_{X,p}.\] Thus the base locus of $\chi$ is precisely $\Omega_+$, and the ordinary blow-up $\pi\colon W=\Bl_{\Omega_+}X\to X$ resolves $\chi$. Let $\varphi\colon W  \rightarrow Y$ be the induced morphism.

Denote by $E_p$ the exceptional divisor of the ordinary blow-up of $p\in\Sing(X)$, and write $E=\sum_{p\in\Omega_+}E_p$. By \cite[\S4.1]{GrebRollenske2011}
we have \[E_p \cong \mathbb P^3, \quad E_p|_{E_p}\cong \mathcal{O}_{\mathbb{P}^3}(-2), 
\quad K_W = \pi^*K_X+E,\] and $\pi$ resolves the singularities in $\Omega_+$. Thus, since $X$ was normal, $W$ is normal.

Let $X',W',\pi',\varphi'$, and $\chi'$ be copies of $X,W,\pi,\varphi$, and $\chi$, respectively. Let $\tau$ be an element of $G\setminus H$ that on $X$ acts by swapping $x_1$ and $y_1$ and on $Y$ acts by swapping $u_1$ and $v_1$. Put $\nu=(\varphi')^{-1}\circ\tau\circ\varphi$. We obtain the following commutative diagram.

% https://q.uiver.app/#q=WzAsNixbMCwyLCJYIl0sWzIsMCwiWSJdLFs0LDIsIlciXSxbNiwyLCJXIl0sWzgsMCwiWSciXSxbMTAsMiwiWCciXSxbMSwwLCJcXHBpIiwyXSxbMSwyLCJcXHZhcnBoaSJdLFswLDIsIlxcY2hpIiwwLHsic3R5bGUiOnsiYm9keSI6eyJuYW1lIjoiZGFzaGVkIn19fV0sWzIsMywiUl9XIl0sWzQsNSwiXFxwaSciXSxbNSwzLCJcXGNoaSciLDIseyJzdHlsZSI6eyJib2R5Ijp7Im5hbWUiOiJkYXNoZWQifX19XSxbNCwzLCJcXHZhcnBoaSciLDJdLFsxLDQsIlxcbnUiLDAseyJzdHlsZSI6eyJib2R5Ijp7Im5hbWUiOiJkYXNoZWQifX19XV0=
\[\begin{tikzcd}[sep=scriptsize]
	&& W &&&&&& {W'} && \\
	\\
	X &&&& Y && Y &&&& {X'}
	\arrow["\nu", dashed, from=1-3, to=1-9]
	\arrow["\pi"', from=1-3, to=3-1]
	\arrow["\varphi", from=1-3, to=3-5]
	\arrow["{\varphi'}"', from=1-9, to=3-7]
	\arrow["{\pi'}", from=1-9, to=3-11]
	\arrow["\chi", dashed, from=3-1, to=3-5]
	\arrow["{\tau}", from=3-5, to=3-7]
	\arrow["{\chi'}"', dashed, from=3-11, to=3-7]
\end{tikzcd}\]

Identifying $X'$ with $X$, define \[\gamma_+ = (\chi')^{-1} \circ\tau\circ\chi,\quad \gamma_- = \tau^{-1} \circ \gamma_+\circ\tau.\] Since $\chi$ and $\chi'$ are $H_n$-maps and $\tau$ normalises $H_n$, $\gamma_{\pm}$ are birational $H_n$-maps. Put $\Gamma = \langle \gamma_{+}, \gamma_{-}\rangle$.

\begin{lemma}
\label{lem:degree-descent}
    Let $\M$ be an $H_n$-invariant mobile linear system such that $\lambda \M \sim_{\mathbb Q}-K_X$ for some positive rational $\lambda$. Let $b_{\pm} = \ord_{E_p}(\lambda \M)$ for $p \in \Omega_{\pm}$. Then there exists $\gamma \in \Gamma$ such that, for $\M' = \gamma_*\M$ with $\lambda'\M' \sim_{\mathbb Q}-K_X$, we have $b_{\pm}' = \ord_{E_p}(\lambda' \M') \leq 1$ for every $p \in \Omega_{\pm}$.
\end{lemma}
\begin{proof}
By symmetry, it suffices to compute the change in degree under $\gamma_+$. To this end, we first show that $\varphi$, and hence also its copy $\varphi'$, is small. Indeed, $\varphi$ can only contract toric divisors. The toric divisors on $W$ are either strict transforms of toric divisors on $X$ or exceptional divisors $E_p$. By restricting $\chi$ to a toric divisor on $X$, we see that the resulting map is birational onto its image. Hence, $\varphi$ does not contract the strict transforms of toric divisors on $X$. On the other hand, $\varphi$ cannot contract the exceptional divisors $E_p$. Indeed, $\varphi$ is not constant on $E_p$, for otherwise $\chi$ would be regular at $p$. Since $E_p\cong\mathbb P^3$ and every non-constant morphism from $\mathbb P^3$ is finite onto its image, we have $\dim\varphi(E_p)=3$. Thus $\varphi$ and $\varphi'$ are small. It follows that $\nu=(\varphi')^{-1}\circ\tau\circ\varphi$ is also small.

Note that since $\tau$ exchanges the two $H_n$-orbits of toric divisors on $Y$, $\nu$ exchanges $E$ and $\widetilde D$: \[\nu_*E = \widetilde{D'}, \quad \nu_*\widetilde{D} = E'.\] 

Let us now compute the degree of the transformed system. On $W$, we have $\pi^*(\lambda\M)\sim_{\mathbb Q}\pi^*D$. By definition of $b_+$, we have $\pi^*(\lambda\M)=\lambda\widetilde{\M}+b_+E$, while a local calculation gives $\pi^*D=\widetilde D+2E$. Thus, \[\lambda\widetilde{\M} \sim_{\mathbb{Q}}\widetilde{D}+(2-b_{+})E.\] Next, $\nu$ exchanges $\widetilde D$ and $E$, and $\pi'$ contracts $E'$. Thus, we obtain $(\gamma_+)_*(\lambda\M)\sim_{\mathbb Q}(2-b_+)D$. Similarly, $(\gamma_-)_*(\lambda\M)\sim_{\mathbb Q}(2-b_-)D$.

Suppose now that at least one of the orders $b_\pm$ is greater than $1$, say $b_+>1$. Since $(\gamma_+)_*(\lambda\M)$ is still mobile and non-zero, we have $2-b_+>0$. Thus $\lambda'=\frac{\lambda}{2-b_+}>\lambda$. Since $2/\lambda$ is a positive integer and strictly decreases at each step, the process terminates. Hence, after applying an element of $\Gamma$, we obtain $b'_\pm\leq1$, as desired.
\end{proof}

\subsection{Centres at the singular points}
\begin{lemma}
\label{lem:singular-centres}
After applying a map from $\Gamma$ and renormalising $\lambda$, neither $\Omega_+$ nor $\Omega_-$ is an $H_n$-centre of non-canonical singularities of $(X,\lambda\M)$.
\end{lemma}
\begin{proof}
Let $\pi\colon\widetilde X\to X$ be the ordinary blow-up of a singular point $p\in X$. As in \S\ref{sec:degree-descent}, $E_p\cong\mathbb P^3$, $E_p\vert_{E_p}\cong\mathcal O_{\mathbb P^3}(-2)$, and $K_{\widetilde X}=\pi^*K_X+E_p$.
Let $P_n\subseteq\Aut(E_p)$ be the group induced by the stabiliser
of $p$ in $H_n$. Then $P_n\cong(\mu_n)^3\rtimes S_4$, where
$(\mu_n)^3$ acts diagonally and $S_4$ acts by permutations
of coordinates. Consequently, $P_n$ is transitive as a subgroup of $\PGL_4$. Since $n\geq4$, distinct monomials of the same degree at most three have distinct diagonal characters. Thus a semi-invariant of degree one, two, or three must be a monomial. Its four exponents must be equal by the transitivity of $S_4$ on the coordinates, which is impossible. The group $P_n$ is not isomorphic to $A_5$, since its order is greater than 60 for $n \geq 4$, so
\cite[Corollary~4.4]{CheltsovShramov2011Exceptional} gives
$\alpha_{P_n}(\mathbb P^3)\ge1$;
the toric boundary then gives equality.

By Lemma~\ref{lem:degree-descent}, we may assume that $b=\ord_{E_p}(\lambda\M)\leq1$.
The restricted system satisfies $\lambda\widetilde\M|_{E_p}\sim_{\mathbb Q}2b\mathcal O(1)$, so the bound on the alpha-invariant and inversion of adjunction imply that
$(\widetilde X,E_p+\lambda\widetilde\M)$ is log-canonical near $E_p$.

We have \[K_{\widetilde{X}}+\lambda\widetilde{\M}+(b-1)E_p =\pi^*(K_X+\lambda \M).\] Let $\nu$ be a log resolution of $(\widetilde{X}, \lambda\widetilde{\M}+E_p)$. Then $\pi \circ \nu$ is a log resolution of $(X, \lambda\M)$. Denote by $F_i$ the $\nu$-exceptional divisors whose centres
are contained in $E_p$, and by $G_j$ the remaining
$\nu$-exceptional divisors. We have \[K_{\widehat{\widetilde{X}}}+\lambda\widehat{\widetilde{\M}}+\widehat E_p +\sum_i d_iF_i+\sum_j e_jG_j =\nu^*(K_{\widetilde X}+\lambda\widetilde{\M}+E_p),\] where $d_i \leq 1$ by log-canonicity. Then \[K_{\widehat{\widetilde{X}}}+\lambda\widehat{\widetilde{\M}}+\widehat{E}_p + \sum_{i}d_iF_i +\sum_j e_jG_j +(b-2)\nu^*E_p=\nu^*(\pi^*(K_{X}+\lambda \M)).\] Since $\widetilde{X}$ is smooth near $E_p$ and $E_p$ is Cartier, we have $\nu^*E_p = \widehat{E}_p+\sum_i c_iF_i$, where $c_i \in \mathbb{Z}_{>0}$. Thus, \[K_{\widehat{\widetilde{X}}}+\lambda\widehat{\widetilde{\M}}+(b-1)\widehat{E}_p + \sum_{i}(d_i-(2-b)c_i)F_i+\sum_j e_jG_j=\nu^*(\pi^*(K_{X}+\lambda \M)).\] Since $d_i\leq1$, $c_i\geq1$, and $b\leq1$, we have $d_i-(2-b)c_i\leq b-1\leq0$ for every $i$. This proves canonicity over $p$, as desired.
\end{proof}

\subsection{Conclusion of the proof}
\begin{proof}[Proof of Theorem~\ref{main-theorem}]
Since $\gamma_*\M$ is mobile and $H_n$-invariant for every $\gamma\in\Gamma$, it follows from Lemmas~\ref{lem:torus-centres}, \ref{lem:boundary-centres}, and~\ref{lem:singular-centres} that there exists $\gamma\in\Gamma$ such that the pair $(X,\lambda'\gamma_*\M)$ is canonical, where $\lambda'\gamma_*\M\sim_{\mathbb Q}-K_X$. Applying Theorem~\ref{thm:Noether-Fano} to the subgroup $\langle\Aut^{H_n}(X),\Gamma\rangle$, we conclude that $X$ is $H_n$-birationally rigid.

On the other hand, $\psi\colon X\dashrightarrow Y$ is a birational $G_n$-map, and $Y$ is a $G_n$-Fano fourfold not isomorphic to $X$. Thus $X$ is not $G_n$-birationally rigid.
\end{proof}

\begin{corollary}
For $n \geq 4$, \[\Bir^{H_n}(X) = \langle \Aut^{H_n}(X), \gamma_{\pm}\rangle.\]
\end{corollary}
\begin{proof}
    This follows directly from Theorem~\ref{thm:Noether-Fano}.
\end{proof}
\begin{remark}
Note that the same constructions can be performed in other dimensions, but they yield a counterexample to the Cheltsov--Koll\'ar question only in dimension four. Let $d\geq2$ be the dimension of the varieties. Let $X_d$ be the quotient of $(\mathbb{P}^1)^d$ by the involution \[
\iota_d\colon([x_1:y_1],[x_2:y_2],\dots,[x_d:y_d])
\mapsto([-x_1:y_1],[-x_2:y_2],\dots,[-x_d:y_d]),
\] and let $Y_d$ be the complete intersection of $d-1$ quadrics in $\mathbb P^{2d-1}$ given by \[
 Y_d=\{u_1v_1=u_2v_2=\dots=u_dv_d\}\subset\mathbb P^{2d-1}_{[u_1:v_1:u_2:v_2:\dots:u_d:v_d]}.
\] Let $T^{(d)}$ be the open torus of $X_d$, $G^{(d)}$ be the group generated by permutations of the factors and inversions $[x_i:y_i]\mapsto[y_i:x_i]$, and $H^{(d)}$ be its subgroup allowing inversions in an even number of factors. As before, define
\[
 H^{(d)}_n=T^{(d)}[n]\rtimes H^{(d)},\quad G^{(d)}_n=T^{(d)}[n]\rtimes G^{(d)}.
\] The singular points of $X_d$ form a single $G_n^{(d)}$-orbit and two $H_n^{(d)}$-orbits $\Omega_+^{(d)}$ and $\Omega_-^{(d)}$, according to the even or odd number of infinite coordinates. Then there is still a birational $G_n^{(d)}$-map $\psi_d\colon X_d\dashrightarrow Y_d$ induced by the rational map \[\widebar{\psi}_d\colon (\PP)^d\dashrightarrow Y_d,\quad (z_1,z_2,\dots,z_d)\mapsto[z_1:z_1^{-1}:z_2:z_2^{-1}:\dots:z_d:z_d^{-1}].\] The map $\psi_d$ starts by blowing up all the points of $\Sing(X_d)$. For $d=2$, the surface $X_2$ is a non-terminal del Pezzo surface. Blowing up either of the two orbits $\Omega_\pm^{(2)}$ gives a fibration over $\mathbb P^1$.

Suppose now that $d\geq3$. Then the map $\psi_d\colon X_d\dashrightarrow Y_d$ shows that $X_d$ is not $G_n^{(d)}$-birationally rigid. However, for $d\neq4$, $X_d$ is not $H_n^{(d)}$-birationally rigid either. For $d\geq5$ or $d = 3$, the $H_n^{(d)}$-links analogous to $\gamma_\pm$ start by blowing up the respective orbits $\Omega_\pm^{(d)}$, continue with small birational modifications, and end with the contraction of the strict transforms of the boundary divisors. The resulting $H^{(d)}_n$-Fano varieties $X^{\pm}_{d}$ are not isomorphic to $X_d$. More explicitly, the fan of $X_d^\pm$ is the face fan of the convex hull of the vertices of $[-\frac12,\frac12]^d$ with an even (respectively, odd) number of negative coordinates. For $d=3$, these are the links described in \cite[Lemmas~5.2 and~5.3]{ToricGsolid}, with $X_3\cong X_{24}$, $Y_3\cong V_4$, and $X_3^\pm\cong\mathbb P^3$.

The reason why these links are symmetric only in dimension four is the following. We blow up half of the singular points of $X_d$, which correspond to the vertices of a $d$-dimensional hypercube. Thus, we blow up $2^{d-1}$ points. On the other hand, we contract the strict transforms of the boundary divisors, which correspond to the $2d$ facets of the hypercube. These two numbers coincide only for $d=4$, in which case the links turn out to be symmetric. For $d\neq4$, they differ, and, consequently, the links cannot be symmetric.
\end{remark}
\begin{remark}
The symmetry exhibited by $\gamma_+$ and $\gamma_-$ is a birational
realisation of $D_4$-triality (see \cite[\S20.3]{FultonRepTheory}). Indeed, the group $H$ of even signed
permutations is the Weyl group $W(D_4)$. Consider three $H$-invariant sets of valuations: \[\mathcal{E}_{\pm} = \{\ord_{E_p} \mid p \in \Omega_{\pm}\},\quad \mathcal{D} = \{\ord_{D_i}\mid i \in \{1,2,\dots,8\}\},\] where $D_i$ are the boundary divisors on $X$. As $W(D_4)$-sets, these identify respectively with the weights of the two half-spin representations and the vector representation of $\operatorname{Spin}_8$. These are the three minuscule representations
corresponding to the three outer vertices of the $D_4$ Dynkin diagram,
permuted by triality. The link $\gamma_+$ exchanges $\mathcal D$ and $\mathcal E_+$ and
preserves $\mathcal E_-$, while $\gamma_-$ exchanges $\mathcal D$ and
$\mathcal E_-$ and preserves $\mathcal E_+$. Their induced permutations
of these three configurations are therefore the two triality
transpositions generating $S_3$. Thus the identity and the two
links realise the three configurations as the boundary divisors of
models isomorphic to $X$.
\end{remark}

\bibliographystyle{alpha}
\bibliography{refs}

\end{document}